\documentclass[11pt]{article}

\usepackage[T1]{fontenc}
\usepackage[a4paper,margin=1in]{geometry}
\usepackage{amsmath,amssymb,amsthm,mathtools}
\usepackage{newtxtext,newtxmath}
\usepackage{microtype}
\usepackage{hyperref}
\mathtoolsset{showonlyrefs}
\hypersetup{
  hidelinks,
  pdftitle={Freeness and Modular Projections of Hyperplane Arrangements},
  pdfauthor={Weikang Liang},
  pdfsubject={Freeness of hyperplane arrangements under modular projections},
  pdfkeywords={Free hyperplane arrangement, modular flat, fiber arrangement, logarithmic derivation}
}
\theoremstyle{plain}
\newtheorem{theorem}{Theorem}[section]
\newtheorem{proposition}[theorem]{Proposition}
\newtheorem{corollary}[theorem]{Corollary}
\newtheorem{lemma}[theorem]{Lemma}
\theoremstyle{definition}

\newtheorem{example}[theorem]{Example}
\theoremstyle{remark}

\newcommand{\C}{\mathbb C}
\newcommand{\A}{\mathcal A}
\newcommand{\F}{\mathcal F}
\newcommand{\G}{\mathcal G}
\newcommand{\D}{\mathcal D}

\DeclareMathOperator{\exps}{exp}
\DeclareMathOperator{\Der}{Der}
\DeclareMathOperator{\im}{im}
\DeclareMathOperator{\coker}{coker}
\DeclareMathOperator{\Supp}{Supp}

\newcommand{\smeq}{\mathrel{\doteq}}
\newcommand{\arx}[1]{\href{https://arxiv.org/abs/#1}{arXiv:#1}}
\newcommand{\doi}[2]{\href{https://doi.org/#1}{#2}}

\allowdisplaybreaks[2]

\renewenvironment{abstract}
  {\begin{list}{}{\setlength{\leftmargin}{\parindent}\setlength{\rightmargin}{\parindent}}%
   \item\relax\small\noindent\textsc{Abstract.}\ }
  {\end{list}}
\renewcommand{\footnoterule}{\kern-3pt\hrule width 1in\kern2.6pt}

\begin{document}
{\centering
  {\Large\bfseries
    Freeness and Modular Projections of Hyperplane Arrangements\par}

  \vspace{12pt}

  {\large Weikang Liang\par}
  \vspace{6pt}
  {\small\upshape
    College of Science, National University of Defense Technology,\\
    Changsha 410073, Hunan, P.~R. China\par}
}

\begingroup
\renewcommand{\thefootnote}{}
\makeatletter
\let\@footnotetext\H@@footnotetext
\long\def\@makefntext#1{\parindent=1.8em\noindent\hspace*{\parindent}#1}
\makeatother
\footnotetext{%
\textit{E-mail address.}\enspace
\href{mailto:liangweikang08@163.com}{\texttt{liangweikang08@163.com}}\par
}
\endgroup

\begin{abstract}
Let \(X\) be a flat of a central hyperplane arrangement \(\A\)
in a complex vector space \(V\). The hyperplanes of \(\A\) containing
\(X\) induce an arrangement \(\overline{\A_X}\) in \(V/X\).
For any \(v\) in the complement of \(\overline{\A_X}\), let \(\F_v\)
be the affine arrangement cut out on the fiber over \(v\) by the
remaining hyperplanes.
If \(X\) is modular, we prove that
\(\A\) is free if and only if \(\overline{\A_X}\) and the cone over \(\F_v\)
are both free.
This settles a conjecture of Falk and Proudfoot and establishes its converse.
If \(\A\) is free, we prove that \(X\) is modular if and only if every
logarithmic derivation of \(\overline{\A_X}\) lifts to \(\A\).
More precisely, the locus where local lifting fails is the union of all
flats \(Y\) for which \(X+Y\) is not a flat.
We also reduce Terao's conjecture over \(\C\) to arrangements with only
trivial modular flats.
\end{abstract}

\section{Introduction}\label{sec:intro}

A \emph{central arrangement} \(\A\) is a finite set of linear hyperplanes
in a finite-dimensional complex vector space~\(V\). We denote its
complement by \(M(\A)\). The \emph{flats} of \(\A\) are the intersections
of its hyperplanes, including the empty intersection \(V\).
Ordered by reverse inclusion, they form the intersection
lattice \(L(\A)\). A flat \(X\) is \emph{modular} if \(X+Y\in L(\A)\)
for every \(Y\in L(\A)\). We call \(V\), the hyperplanes in \(\A\)
and their common intersection the \emph{trivial modular flats}.
If this intersection is \(\{0\}\), we call \(\A\) \emph{essential}.
For \(X\in L(\A)\), let \(\A_X=\{H\in\A:X\subseteq H\}\) be the
\emph{localization} of \(\A\) at \(X\). We call its essentialization
\(\overline{\A_X}=\{H/X:H\in\A_X\}\) the base arrangement for the
projection \(\pi\colon V\to V/X\).
We write \(\chi(\A,t)\) for the characteristic polynomial of \(\A\).
Suppose that \(X\) is modular.
Stanley~\cite[Theorem~2]{Sta} proved that \(\chi(\overline{\A_X},t)\)
divides \(\chi(\A,t)\), and Brylawski~\cite{Bry} described the quotient
combinatorially. For a geometric description, fix
\(v\in M(\overline{\A_X})\) and let
\[
 \F_v=\{H\cap\pi^{-1}(v):H\in\A\setminus\A_X\}
\]
be the \emph{fiber arrangement} in \(\pi^{-1}(v)\).
The Poincar\'e polynomial identity of Falk and Proudfoot~\cite{FP} gives
\[
 \chi(\A,t)=\chi(\overline{\A_X},t)\chi(\F_v,t).
\]
Chen, Liang, Wang and Zhao~\cite[Corollary~3.9]{CLWZ} gave a combinatorial
description of the intersection poset of \(\F_v\) and obtained the same
factorization for essential arrangements over an arbitrary infinite field.

For an essential complex arrangement \(\A\) and a one-dimensional
modular flat \(X\), Terao~\cite{Ter} proved that the projection \(\pi\)
induces a fiber bundle \mbox{\(M(\A)\to M(\overline{\A_X})\)}
with fiber \(M(\F_v)\) over \(v\).
Paris~\cite{Par} extended this result to arbitrary modular flats.
The \emph{cone} \(c\F_v\) is obtained by homogenizing the defining
equations of \(\F_v\) in a new variable \(s\) and adjoining \(s=0\).
Since \(M(c\F_v)\cong M(\F_v)\times\C^\times\),
the homotopy exact sequence shows that if
\(M(\overline{\A_X})\) and \(M(c\F_v)\) have vanishing higher homotopy
groups, then so does \(M(\A)\)~\cite[Corollary~3.3]{FP}.
The module \(D(\A)\) of logarithmic derivations consists of the
polynomial vector fields on \(V\) tangent to every \(H\in\A\).
We call \(\A\) \emph{free} if \(D(\A)\) is free over the coordinate
ring \(\C[V]\). A conjecture of Falk and Proudfoot~\mbox{\cite[Conjecture~3.11]{FP}} asserts
that if \(X\) is modular and both \(\overline{\A_X}\) and \(c\F_v\)
are free, then \(\A\) is free.
Le, Lowen and McCullough~\cite[Section~9]{LLM} also discuss it in connection
with Koszul Orlik--Solomon algebras.

Hager~\cite[Lemma~4.2.3 and Theorem~4.2.4]{Hag} studied this conjecture
under additional hypotheses on lifts of a basis of \(D(\overline{\A_X})\)
and on polynomial families of logarithmic derivations on the fibers.
For an essential arrangement \(\A\) and a one-dimensional modular flat \(X\),
R\"ohrle showed that the freeness of \(\A_X\) implies that of \(\A\)
(see~\mbox{\cite[Proposition~3.3\textit{(ii)}]{MRT}} and~\cite[Remark~2.8]{Roh}).
In this case \(c\F_v\) is an arrangement of lines through the origin
in \(\C^2\) and hence free. We prove the conjecture and its converse.

\begin{theorem}\label{thm:main}
For any modular flat \(X\) and \(v\in M(\overline{\A_X})\),
\(\A\) is free if and only if \(\overline{\A_X}\) and \(c\F_v\) are free.
\end{theorem}

Terao's conjecture~\mbox{\cite[Conjecture~4.138]{OT}} asserts that
over \(\C\) the freeness of \(\A\) depends only on \(L(\A)\).
For a nontrivial modular flat \(X\), both \(\overline{\A_X}\) and \(c\F_v\)
have fewer hyperplanes than \(\A\), and their intersection lattices are
determined by \(L(\A)\) and \(X\) (see~\cite[Theorem~2.4]{FP}).
It follows from Theorem~\ref{thm:main} that if Terao's conjecture is false,
neither arrangement in a counterexample with the fewest hyperplanes
has a nontrivial modular flat~(Corollary~\ref{cor:terao}).

Now let \(X\in L(\A)\) be arbitrary. Put \(R=\C[V/X]\) and \(S=\C[V]\).
We regard \(R\) as a subring of \(S\) via \(\pi^*\).
Restriction to \(R\) induces an \(S\)-linear map
\begin{equation}\label{eq:rho}
 \rho_X\colon D(\A)\longrightarrow S\otimes_R D(\overline{\A_X}),\qquad
 \theta\longmapsto \theta|_R.
\end{equation}
We call \(\theta\in D(\A)\) a \emph{lift} of
\(\eta\in S\otimes_R D(\overline{\A_X})\) if \(\rho_X(\theta)=\eta\).
Identifying \(\delta\in D(\overline{\A_X})\) with \(1\otimes\delta\),
we see that \(\rho_X\) is surjective if and only if every such \(\delta\) has a lift.
We write \(\Supp_S(\coker\rho_X)\) for the set of points \(p\in V\)
at which the localization \((\rho_X)_p\) is not surjective.

\begin{theorem}\label{thm:support}
\setlength{\belowdisplayskip}{6pt plus 1pt minus 1pt}
Let \(\A\) be a free arrangement and \(X\in L(\A)\). Then
\begin{equation}\label{eq:support}
 \Supp_S(\coker\rho_X)=
 \bigcup_{\substack{Y\in L(\A)\\ X+Y\notin L(\A)}}Y.
\end{equation}
In particular, \(X\) is modular if and only if every
\(\delta\in D(\overline{\A_X})\) has a lift.
\end{theorem}

\section{Proofs of the main theorems}\label{sec:proof}

\begingroup
\setlength{\abovedisplayskip}{7pt plus 2pt minus 3pt}
\setlength{\belowdisplayskip}{7pt plus 2pt minus 3pt}

For each \(H\in\A\), choose \(\alpha_H\in V^*\) with
\(H=\ker\alpha_H\). For \(\mathcal H\subseteq\A\) and \(Y\in L(\A)\),
put \(Q(\mathcal H)=\prod_{H\in\mathcal H}\alpha_H\) and
\(Q_Y=Q(\A\setminus\A_Y)\). Then
\[
 D(\A)=\{\theta\in\Der_{\C}(S):\theta(\alpha_H)\in\alpha_H S
                         \text{ for every }H\in\A\}.
\]
Since \(Q(\A)\Der_{\C}(S)\subseteq D(\A)\), we have
\(\operatorname{rank}_S D(\A)=\dim V\).
A derivation \(\theta\) is homogeneous of polynomial degree \(d\) if
all its nonzero coefficients are homogeneous of degree \(d\).
For \(\theta\ne0\), we then write \(\deg\theta=d\). If \(\A\) is free, the
degrees of a homogeneous \(S\)-basis of \(D(\A)\) are the \emph{exponents}
of \(\A\). We write \(\exps(\A)\) for this multiset, including zeros,
and \(\uplus\) for multiset union.

Let \(X\in L(\A)\) and put \(W=V/X\). Choose a linear section of
\(\pi\colon V\to W\) and identify \(V\) with \(W\oplus X\).
Let \(x\) and \(y\) be coordinates on \(W\) and \(X\), respectively.
Then \(R=\C[W]\) and \(S=R[y]\).
For \(\theta\in D(\A)\), write
\(\theta|_R=\sum_\nu y^\nu\delta_\nu\), where
\(\delta_\nu\in\Der_{\C}(R)\). If \(H\in\A_X\), then \(\alpha_H\in R\).
Comparing coefficients of \(y^\nu\) in \(\theta(\alpha_H)\in\alpha_H S\)
gives
\(\delta_\nu(\alpha_H)\in\alpha_H R\). Thus
\(\delta_\nu\in D(\overline{\A_X})\) for every \(\nu\).
Hence the map~\eqref{eq:rho} is well defined and graded.
Put \(K_X=\ker\rho_X\).
It consists of the logarithmic derivations of \(\A\) tangent to the
fibers of \(\pi\).

Write \(M_p\) for the localization of an \(S\)-module \(M\) at \(p\in V\).
Let \(\mathfrak m\) be the homogeneous maximal ideal of \(S\).
If \(M\) is finitely generated and graded with \(M_{\mathfrak m}\) free,
then \(M\) is graded free. Indeed, reducing the free \(S_{\mathfrak m}\)-module
\(M_{\mathfrak m}\) modulo \(\mathfrak m S_{\mathfrak m}\) gives
\(\dim_{\C}(M/\mathfrak m M)=\operatorname{rank}_S M\).
Thus a minimal homogeneous generating set of \(M\) has
\(\operatorname{rank}_S M\) elements and is linearly independent over
the fraction field of \(S\).
In particular, every graded direct summand of a finite graded free
\(S\)-module is graded free.

For \(Y\in L(\A)\), a linear section of \(V\to V/Y\) identifies
\(\A_Y\) with the product of \(\overline{\A_Y}\) and the empty
arrangement in \(Y\). By~\cite[Proposition~4.14]{OT},
\begin{equation}\label{eq:essential}
 D(\A_Y)\cong (S\otimes_{\C}Y)
 \oplus \bigl(S\otimes_{\C[V/Y]}D(\overline{\A_Y})\bigr).
\end{equation}

\begin{lemma}[{\cite[Proposition~4.28 and Theorem~4.37]{OT}}]\label{lem:local}
For every \(Y\in L(\A)\), the freeness of \(\A\) implies that of \(\A_Y\).
Moreover, \(\A_Y\) is free if and only if \(\overline{\A_Y}\) is free.
When they are free,
\[
 \exps(\A_Y)=\exps(\overline{\A_Y})\uplus\{\underbrace{0,\ldots,0}_{\dim Y}\}.
\]
\end{lemma}

We shall use two lemmas on polynomial congruences. Let \(A\) be a
polynomial ring over \(\C\) with its standard grading and let
\(P=(P_1,\ldots,P_q)\) be a tuple of pairwise coprime nonzero polynomials in \(A\).
For nonzero linear forms \(\alpha_1,\ldots,\alpha_q\in(\C^m)^*\),
not necessarily distinct, put
\[
 K(P)=\{g\in A^m:\alpha_a(g)\in P_a A\text{ for }1\le a\le q\}.
\]
We regard the elements of \(A^m\) as column vectors and write
\(f\smeq g\) if \(f=cg\) for some \(c\in\C^\times\).
The first lemma is a variant of Saito's criterion~\cite{Sai}.

\begin{lemma}\label{lem:det}
Let \(g_1,\ldots,g_m\in K(P)\). Then
\[
 P_1\cdots P_q\mid\det(g_1,\ldots,g_m),
\]
with equality up to a nonzero constant if and only if
\(g_1,\ldots,g_m\) form an \(A\)-basis of \(K(P)\).
\end{lemma}

\begin{proof}
We follow the proof of~\cite[Theorem~4.19]{OT}.
Put \(G=(g_1,\ldots,g_m)\) and \(Q=P_1\cdots P_q\).
For each \(a\), take \(\alpha_a\) as the first coordinate on \(\C^m\).
This change of coordinates multiplies \(\det G\) by a nonzero constant
and makes every entry in the first row divisible by \(P_a\).
Thus \(Q\mid\det G\) since the \(P_a\) are pairwise coprime.
If \(\det G\smeq Q\), Cramer's rule gives \(G^{-1}g\in A^m\)
for every \(g\in K(P)\).

Conversely, suppose that the columns of \(G\) form a basis of \(K(P)\).
Every matrix with \(m\) columns in \(K(P)\) is of the form \(GB\)
with \(B\in A^{m\times m}\), so its determinant is divisible by \(\det G\).
In particular, \(\det G\) divides \(Q^m\) and, for each \(a\), \(Q(Q/P_a)^{m-1}\),
since the columns of
\[
 QI_m,\qquad \operatorname{diag}(Q,Q/P_a,\ldots,Q/P_a)
\]
belong to \(K(P)\) in the coordinates chosen for \(\alpha_a\).
The greatest common divisor of these determinants is \(Q\).
Hence \(\det G\smeq Q\).
\end{proof}

Suppose now that each \(P_a\) is a product of linear forms.
For a subspace \(U\) of the degree-one component \(A_1\), let
\(P_{a,U}\) be the product of the linear factors of \(P_a\)
in \(U\), counted with multiplicity. An empty product is \(1\).
For \(b_1,\ldots,b_q\in A\), consider the system of congruences
\[
 \alpha_a(g)\equiv b_a\pmod{P_a}\qquad (1\le a\le q).
\]
Replacing each \(P_a\) by \(P_{a,U}\) gives the reduced system for \(U\).

\begin{lemma}\label{lem:congruence}
Suppose that \(K(P)\) is free. The system has a solution in \(A^m\)
if the reduced system has a solution for every \(U\) spanned by at
most two linear factors of \(P_1\cdots P_q\).
\end{lemma}

\begin{proof}
Put \(Q=P_1\cdots P_q\) and \(b=(b_1,\ldots,b_q)^{\mathsf t}\).
Suppose that the system has no solution. Choose a divisor \(d\) of \(Q\)
such that the system with right-hand side \(db\) has no solution and
\(\deg d\) is maximal. Let \(U\) be the span of the linear factors of \(Q/d\).
If \(\dim U\le2\), the reduced system for \(U\) has a solution by hypothesis.
Since \(P_a/P_{a,U}\mid d\) for every \(a\), multiplying this solution
by \(d\) would give a solution for \(db\), contrary to the choice of \(d\).
Hence \(\dim U\ge3\).

Choose three linearly independent factors \(x_1,x_2,x_3\) of \(Q/d\)
and extend them to a basis of \(A_1\). By the maximality of \(\deg d\),
the system with right-hand side \(x_i db\) has a solution \(u_i\in A^m\)
for \(1\le i\le3\). Put \(K=K(P)\).
Then \(w_{ij}=x_i u_j-x_j u_i\in K\) for \(i<j\), and
\[
 x_3w_{12}=x_2w_{13}-x_1w_{23}\in(x_1,x_2)K.
\]
Since \(K\) is free, multiplication by \(x_3\) on \(K/(x_1,x_2)K\)
is injective. Thus \(w_{12}=x_1v_2-x_2v_1\) for some \(v_1,v_2\in K\).
It follows that
\[
 x_1(u_2-v_2)=x_2(u_1-v_1).
\]
Since \(x_1\) and \(x_2\) are coprime, there is \(g\in A^m\) such that
\(u_i-v_i=x_i g\) for \(i=1,2\). Thus for every \(a\),
\[
 P_a\mid x_i\bigl(\alpha_a(g)-db_a\bigr)\qquad(i=1,2).
\]
Since \(x_1\) and \(x_2\) are coprime, these two divisibilities give
\(P_a\mid\alpha_a(g)-db_a\) for every \(a\).
Hence \(g\) is a solution for \(db\), a contradiction.
\end{proof}

Let \(m=\dim X\), \(T=\C[X]\) and
\(\A^X=\{H\cap X:H\in\A\setminus\A_X\}\). For each \(L\in\A^X\), put
\(\kappa(L)=|\{H\in\A\setminus\A_X:H\cap X=L\}|\).
Write \(\A^X=\{\ker\alpha_1,\ldots,\ker\alpha_q\}\), where the
\(\alpha_a\in X^*\) are nonzero and pairwise nonproportional.
Put \(n_a=\kappa(\ker\alpha_a)\) for \(1\le a\le q\).
After rescaling, the defining forms of the \(n_a\) hyperplanes
meeting \(X\) in \(\ker\alpha_a\) are
\[
 \ell_{aj}=\alpha_a(y)-\beta_{aj}(x)\qquad(1\le j\le n_a),
\]
where \(\beta_{aj}\in W^*\). Put \(P_a(x,y)=\prod_{j=1}^{n_a}\ell_{aj}\).
We identify
\(g=(f_1,\ldots,f_m)^{\mathsf t}\in S^m\) with the derivation
\(\sum_{i=1}^m f_i\partial_{y_i}\). This derivation sends \(\ell_{aj}\)
to \(\alpha_a(g)\) and vanishes on \(R\). Since the \(\ell_{aj}\)
are pairwise coprime, we have
\[
 K_X=\{g\in S^m:\alpha_a(g)\in P_a S\text{ for }1\le a\le q\}.
\]

The flats of \(\overline{\A_X}\) are precisely the quotients \(F/X\)
with \(F\in L(\A)\) and \(X\subseteq F\). Since \(\pi^{-1}(\pi(Y))=X+Y\),
the flat \(X\) is modular if and only if \(\pi(Y)\in L(\overline{\A_X})\)
for every \(Y\in L(\A)\). Suppose that \(X\) is modular. For \(j\ne k\)
the forms \(\beta_{aj}\) and \(\beta_{ak}\) are distinct, so
\begin{equation}\label{eq:diff}
 \pi(\ker\ell_{aj}\cap\ker\ell_{ak})=\ker(\beta_{aj}-\beta_{ak})\in\overline{\A_X}.
\end{equation}
Let \(v\in M(\overline{\A_X})\). Then
\(\beta_{aj}(v)\ne\beta_{ak}(v)\) whenever \(j\ne k\).
Since no two of the \(\alpha_a\) are proportional, these inequalities
show that the forms \(\ell_{aj}(sv,y)\) are pairwise nonproportional.
Thus \(Q(c\F_v)=s\prod_a P_a(sv,y)\).

Let \(H_\infty=\{s=0\}\) and put
\(K_v=\{\theta\in D(c\F_v):\theta(s)=0\}\). Under the identification
\(H_\infty\cong X\), the Ziegler multirestriction~\cite{Zie} of
\(c\F_v\) to \(H_\infty\) is \((\A^X,\kappa)\). Its defining polynomial
is \(\prod_a\alpha_a(y)^{n_a}\). We have
\begin{align*}
 K_v&=\{g\in T[s]^m:\alpha_a(g)\in P_a(sv,y)T[s]\text{ for }1\le a\le q\},\\
 D(\A^X,\kappa)&=\{g\in T^m:\alpha_a(g)\in\alpha_a(y)^{n_a}T\text{ for }1\le a\le q\}.
\end{align*}
The specialization \(x=sv\) induces a map \(K_X\to K_v\), and
\(s=0\) gives the Ziegler restriction \(K_v\to D(\A^X,\kappa)\).
Let \(\theta_E=s\partial_s+\sum_{i=1}^m y_i\partial_{y_i}\) be the
Euler derivation. For \(\theta\in D(c\F_v)\), we have
\(\theta-(\theta(s)/s)\theta_E\in K_v\). Hence
\begin{equation}\label{eq:euler}
 D(c\F_v)=T[s]\theta_E\oplus K_v.
\end{equation}
For the freeness of the Ziegler multirestriction of a free arrangement, see
also~\cite[Theorem~11]{Zie}.

\begin{lemma}\label{lem:line}
Let \(X\) be modular and \(v\in M(\overline{\A_X})\).
\begin{enumerate}
\item If \(K_X\) is free, every homogeneous basis of \(K_X\) specializes
at \(x=sv\) to a basis of \(K_v\).
\item If \(c\F_v\) is free, then \(K_v\) is free and every homogeneous basis
of \(K_v\) specializes at \(s=0\) to a basis of \(D(\A^X,\kappa)\).
\end{enumerate}
\end{lemma}

\begin{proof}
In \textit{(ii)}, \(K_v\) is a graded direct summand of the free module
\(D(c\F_v)\) by~\eqref{eq:euler} and hence is graded free.
For \textit{(i)} and \textit{(ii)}, we specialize the determinant identity
in Lemma~\ref{lem:det} at \(x=sv\) and \(s=0\), respectively.
The polynomials \(P_a(sv,y)\) are pairwise coprime, as are the
\(P_a(0,y)=\alpha_a(y)^{n_a}\), so the same lemma shows that the
specialized vectors form a basis in each case.
\end{proof}
\endgroup

\begin{proposition}\label{prop:vertical}
Let \(X\) be modular and \(v\in M(\overline{\A_X})\).
If \(c\F_v\) is free, then \(K_X\) is free and, for \(X\ne V\),
every homogeneous basis of \(K_v\) lifts to one of \(K_X\) under \(x=sv\).
\end{proposition}

\begin{proof}
By Lemma~\ref{lem:line}\textit{(ii)}, both \(K_v\) and \(D(\A^X,\kappa)\)
are free. If \(X=V\), then \(K_X=D(\A^X,\kappa)\). If \(X=\{0\}\),
then \(K_X=K_v=0\). We may therefore assume that \(0<\dim X<\dim V\).
Since \(\overline{\A_X}\ne\varnothing\), we have \(v\ne0\).
Choose a complement \(W'\) of \(\C v\) in \(W\) and write \(x=sv+z\)
with \(z\in W'\). Then \(S=\C[s,z,y]\).
Fix a homogeneous basis of \(K_v\). For each basis element \(g_0\) of
degree \(d\), we seek \(g\in(S_d)^m\) and \(h_a\in S_{d-n_a}\) such that
\begin{equation}\label{eq:Phi}
 \alpha_a(g)=P_a(sv+z,y)h_a\quad(1\le a\le q),\qquad
 g(s,0,y)=g_0(s,y).
\end{equation}
Here \(S_j\) denotes the homogeneous component of \(S\) of total degree
\(j\), with \(S_j=0\) for \(j<0\).

Let \(I\) be the ideal generated by the coordinates of \(z\).
For a polynomial or a vector of polynomials \(f\), denote by
\([f]_j\) its homogeneous component of degree \(j\) in \(z\).
In order of increasing \(z\)-degree, we construct
\(g_j=[g]_j\in(S_d)^m\) and \(h_{a,j}=[h_a]_j\in S_{d-n_a}\).
Since \(g_0\in K_v\), for each \(a\) we can write
\(\alpha_a(g_0)=P_a(sv,y)h_{a,0}\) with \(h_{a,0}\in T[s]\cap S_{d-n_a}\).
Thus the required identities hold modulo \(I\).
Write \(g_{<k}=\sum_{j<k}g_j\) and \(h_{a,<k}=\sum_{j<k}h_{a,j}\).
Let \(1\le k\le d\) and suppose that the components of \(z\)-degree
less than \(k\) have been chosen so that
\[
 r_a=P_a(sv+z,y)h_{a,<k}-\alpha_a(g_{<k})\in I^k
 \qquad(1\le a\le q).
\]
To obtain a solution modulo \(I^{k+1}\), we need only cancel
\(b_a=[r_a]_k\) for each \(a\).
Since \(P_a(sv+z,y)\equiv P_a(sv,y)\pmod I\), this amounts to finding
\(g_k\) and \(h_{a,k}\) of the prescribed degrees such that
\[
 \alpha_a(g_k)-P_a(sv,y)h_{a,k}=b_a\qquad(1\le a\le q).
\]

\pagebreak[3]
We first solve the congruences
\begin{equation}\label{eq:obstruction}
 \alpha_a(u)\equiv b_a\pmod{P_a(sv,y)}\qquad(1\le a\le q)
\end{equation}
for \(u\in S^m\) without any degree restriction.
Since the \(P_a(sv,y)\) are independent of \(z\), comparing coefficients
of the monomials in \(z\) shows that the solutions of the associated
homogeneous system form the free \(S\)-module \(K_v\otimes_{\C}\C[z]\).
By Lemma~\ref{lem:congruence}, it suffices
to find a solution \(u_U\) of the reduced system for each \(U\)
spanned by at most two of the forms \(\ell_{aj}(sv,y)\).
If \(U=\{0\}\), take \(u_U=0\). If the factors in \(U\) all divide
the same \(P_a(sv,y)\), take \(u_U=b_aw\), where \(w\in X\) satisfies
\(\alpha_a(w)=1\).

Otherwise, \(U\) is spanned by
\(\ell_{a_1j_1}(sv,y)\) and \(\ell_{a_2j_2}(sv,y)\) with \(a_1\ne a_2\).
Since \(\alpha_{a_1}\) and \(\alpha_{a_2}\) are linearly independent,
restriction to \(X\) is injective on \(U\). Hence \(U\) contains
at most one factor of each~\(P_a(sv,y)\).~Put
\[
 J=\{(a,j):\ell_{aj}(sv,y)\in U\},\qquad
 Y=\bigcap_{(a,j)\in J}\ker\ell_{aj}\subseteq V.
\]
Choose \(y_0\in X\) with \(\alpha_{a_i}(y_0)=\beta_{a_i j_i}(v)\)
for \(i=1,2\). Both generators of \(U\) vanish at \((1,y_0)\), so
\((v,y_0)\in Y\). By modularity, \(\pi(Y)\) is a flat of
\(\overline{\A_X}\). Since \(v\in\pi(Y)\cap M(\overline{\A_X})\),
we have \(\pi(Y)=W\).

Choose a linear section of \(\pi|_Y\colon Y\to W\) and write its
restriction to \(W'\) as \(z\mapsto(z,c(z))\).
The translation \(y\mapsto y+c(z)\) eliminates \(z\) from all the
forms \(\ell_{aj}(sv+z,y)\) with \((a,j)\in J\).
Indeed, \((z,c(z))\in Y\), so
\[
 \ell_{aj}(sv+z,y+c(z))=\ell_{aj}(sv,y)\qquad\text{for }(a,j)\in J.
\]
Thus \(\ell_{aj}(sv,y)\) divides \(P_a(sv+z,y+c(z))\) for \((a,j)\in J\), and the
definition of \(r_a\) gives
\[
 r_a(s,z,y+c(z))\equiv -\alpha_a(g_{<k}(s,z,y+c(z)))
 \pmod{\ell_{aj}(sv,y)}.
\]
Since \(r_a\in I^k\) and the coordinates of \(c(z)\) lie in \(I\), we have
\(r_a(s,z,y+c(z))\equiv r_a(s,z,y)\pmod{I^{k+1}}\).
Thus \([r_a(s,z,y+c(z))]_k=[r_a]_k=b_a\).
Put \(u_U=-[g_{<k}(s,z,y+c(z))]_k\).
As \(\ell_{aj}(sv,y)\) is independent of \(z\), taking the component
of \(z\)-degree \(k\) in the displayed congruence gives
\[
 \alpha_a(u_U)\equiv b_a\pmod{\ell_{aj}(sv,y)}
 \qquad\text{for }(a,j)\in J.
\]
Since \(U\) contains at most one factor of each \(P_a(sv,y)\),
\(u_U\) solves the reduced system.

Let \(u\in S^m\) be a solution of~\eqref{eq:obstruction}.
We grade \(S\) by the degree in \(z\) and the total degree.
By the induction hypothesis, \(r_a\in S_d\), so \(b_a\) lies in the
\((k,d)\)-component of \(S\).
Since \(P_a(sv,y)\) has bidegree \((0,n_a)\), the ideal it generates
is bihomogeneous. Thus the \((k,d)\)-component \(g_k\) of \(u\)
also satisfies~\eqref{eq:obstruction}. Put
\(h_{a,k}=(\alpha_a(g_k)-b_a)/P_a(sv,y)\).
If nonzero, \(h_{a,k}\) has bidegree \((k,d-n_a)\).
In particular, \(h_{a,k}=0\) for \(k>d-n_a\).
Since \(r_a-b_a\in I^{k+1}\) and \(h_{a,k}\in I^k\), we obtain
\[
 \begin{aligned}
 &P_a(sv+z,y)h_{a,<k+1}-\alpha_a(g_{<k+1})\\
 &\qquad=r_a-b_a+\bigl(P_a(sv+z,y)-P_a(sv,y)\bigr)h_{a,k}\in I^{k+1}.
 \end{aligned}
\]
This completes the induction.
Taking \(g=g_{<d+1}\) and \(h_a=h_{a,<d+1}\), we have
\(P_a(sv+z,y)h_a-\alpha_a(g)\in I^{d+1}\) for every \(a\).
Each difference belongs to \(S_d\), whereas every
monomial in \(I^{d+1}\) has \(z\)-degree at least \(d+1\).
Thus all the differences vanish.
Since \(g(s,0,y)=g_0(s,y)\) by construction, \(g\) and the \(h_a\)
satisfy~\eqref{eq:Phi}.

Let \(G(s,z,y)\) be the matrix whose columns are the lifts of the
chosen basis elements of \(K_v\). By~Lemma~\ref{lem:det},
\[
 \prod_a P_a(sv+z,y)\mid\det G(s,z,y),\qquad
 \det G(s,0,y)\smeq\prod_a P_a(sv,y).
\]
Since \(\det G(s,z,y)\) is homogeneous and \(\det G(s,0,y)\ne0\),
both determinants have degree \(\sum_a n_a\). Hence
\(\det G(s,z,y)\smeq\prod_a P_a(sv+z,y)\), so the columns of \(G\)
form an \(S\)-basis of \(K_X\).
\end{proof}

Suppose that \(X\) is modular and \(c\F_v\) is free for some
\(v\in M(\overline{\A_X})\). By Lemma~\ref{lem:line} and
Proposition~\ref{prop:vertical}, \(K_X\) is free and any homogeneous basis of
\(K_X\) specializes at \(x=0\) to a basis of \(D(\A^X,\kappa)\).
Lemma~\ref{lem:line}\textit{(i)} and~\eqref{eq:euler} now show
that \(c\F_w\) is free for every \(w\in M(\overline{\A_X})\),
even if \(\overline{\A_X}\) is not free.
This also follows from Abe and Yoshinaga~\cite[Corollary~4.3]{AY}.
Indeed, the cones
have the same Ziegler multirestriction \((\A^X,\kappa)\) and
isomorphic intersection lattices~\cite[Theorem~2.4]{FP}, hence equal
second Betti numbers. These properties are preserved on taking the
quotient by their common center \(\{0\}\oplus\bigcap_a\ker\alpha_a\).
In rank at most two the cones are always free.

Let \(X\) again be an arbitrary flat. Extend
\(\delta\in S\otimes_R D(\overline{\A_X})\) to \(S\) by setting
\(\delta(y_i)=0\) for all \(i\). For \(g=(f_1,\ldots,f_m)^{\mathsf t}\in S^m\),
the derivation \(\delta+\sum_i f_i\partial_{y_i}\) lifts \(\delta\)
if and only if
\begin{equation}\label{eq:psi}
 \alpha_a(g)\equiv\delta(\beta_{aj})\pmod{\ell_{aj}}\qquad(1\le a\le q,\ 1\le j\le n_a).
\end{equation}

\begin{proposition}\label{prop:horizontal}
If \(X\) is modular and \(K_X\) is free, then \(\rho_X\) is surjective.
\end{proposition}

\begin{proof}
Let \(\delta\in S\otimes_R D(\overline{\A_X})\).
We apply Lemma~\ref{lem:congruence} to~\eqref{eq:psi} with the individual
moduli \(\ell_{aj}\), since \(\delta(\beta_{aj})\) may depend on \(j\).
The solution module of the associated homogeneous system is \(K_X\),
which is free by hypothesis.
A single congruence is solvable since \(\alpha_a\ne0\).
Let \(U\) be spanned by two distinct forms \(\ell_{ai}\) and \(\ell_{bj}\).

If \(a\ne b\), then \(\alpha_a\) and \(\alpha_b\) are linearly
independent. Choose \(g\in S^m\) such that
\(\alpha_a(g)=\delta(\beta_{ai})\) and
\(\alpha_b(g)=\delta(\beta_{bj})\).
For any \(\ell_{dk}=c\ell_{ai}+c'\ell_{bj}\in U\), we have
\(\alpha_d=c\alpha_a+c'\alpha_b\) and
\(\beta_{dk}=c\beta_{ai}+c'\beta_{bj}\). Hence
\(\alpha_d(g)=\delta(\beta_{dk})\).

If \(a=b\), put \(\gamma=\beta_{aj}-\beta_{ai}\).
By~\eqref{eq:diff}, \(\ker\gamma\in\overline{\A_X}\), so
\(u=\delta(\gamma)/\gamma\in S\). For \(\ell_{dk}\in U\), restriction
to \(X\) gives \(\alpha_d\in\C\alpha_a\), so \(d=a\). Moreover,
\(\ell_{ak}=\ell_{ai}-c_k\gamma\) for some \(c_k\in\C\).
Choose \(g\in S^m\) such that
\(\alpha_a(g)=\delta(\beta_{ai})+u\ell_{ai}\). Then for each
\(\ell_{ak}\in U\), we have
\[
 \alpha_a(g)-\delta(\beta_{ak})
 =u\ell_{ai}-c_k\delta(\gamma)=u\ell_{ak}.\qedhere
\]
\end{proof}

We next compare the restriction maps for \(\A\) and its localizations.
Let \(X,Y\in L(\A)\) satisfy
\begin{equation}\label{eq:local-condition}
 X+F\in L(\A)\quad\text{for every }F\in L(\A)\text{ containing }Y.
\end{equation}
Taking \(F=Y\), we obtain \(X+Y\in L(\A)\) and hence
\(U=\pi(Y)\in L(\overline{\A_X})\). The flat \(\bar X=(X+Y)/Y\)
is modular in \(\overline{\A_Y}\), since
\(\bar X+(F/Y)=(X+F)/Y\) for every flat \(F\) containing \(Y\).
The induced projection \(\bar\pi\colon V/Y\to W/U\) has kernel
\(\bar X\). Under the identification \(W/U\cong V/(X+Y)\), its
base arrangement and the essentialization of \((\overline{\A_X})_U\)
both coincide with \(\overline{\A_{X+Y}}\).
Denote by \(\rho_{\bar X}\) the map~\eqref{eq:rho} for
\(\overline{\A_Y}\) and \(\bar X\).
For \(X,Y\) satisfying~\eqref{eq:local-condition}, we claim that
\begin{equation}\label{eq:ann}
 \rho_{\bar X}\text{ is surjective}\quad\Longrightarrow\quad Q_Y\coker\rho_X=0.
\end{equation}
Suppose that \(\rho_{\bar X}\) is surjective. Choose complements \(W'\)
of \(U\) in \(W\) and \(X'\) of \(X\cap Y\) in \(X\).
Let \(V'\) be the subspace spanned by \(X'\)
and lifts of a basis of \(W'\) under \(\pi\). Then \(\pi(V')=W'\)
and \(V'\cap X=X'\). Since \(\pi(Y)=U\) and \(U\cap W'=\{0\}\),
we have \(V'\cap Y\subseteq X'\cap Y=\{0\}\).
As \(\dim V'=\dim W'+\dim X'=\dim V-\dim Y\), we obtain
\(V=Y\oplus V'\). The quotient maps identify
\(\pi|_{V'}\colon V'\to W'\) with \(\bar\pi\).
Restriction to \(R\) gives an \(S\)-linear map
\[
 D(\A_Y)\longrightarrow S\otimes_R D((\overline{\A_X})_U).
\]
We apply~\eqref{eq:essential} to \(D(\A_Y)\) and
\(D((\overline{\A_X})_U)\), extending scalars from \(R\) to \(S\)
in the latter case.
Since \(\pi=\pi|_Y\oplus\pi|_{V'}\), the map on the first summands
is induced by \(\pi|_Y\colon Y\to U\), and the map on the second
summands is the scalar extension of \(\rho_{\bar X}\).
Both maps are surjective.

Since \(S\) is free over \(R\), we may regard
\(S\otimes_R D(\overline{\A_X})\) as a submodule of the target.
Thus for every \(\delta\in S\otimes_R D(\overline{\A_X})\) there is
\(\theta\in D(\A_Y)\) with \(\theta|_R=\delta\).
Since \(Q_Y\) is divisible by \(\alpha_H\) for every \(H\in\A\setminus\A_Y\),
we have \(Q_Y\theta\in D(\A)\).
Thus \(Q_Y\delta=\rho_X(Q_Y\theta)\in\im\rho_X\), as claimed.

\pagebreak[3]
\begingroup
\setlength{\abovedisplayskip}{7pt plus 2pt minus 3pt}
\setlength{\belowdisplayskip}{7pt plus 2pt minus 3pt}
\begin{proposition}\label{prop:reverse}
If \(\A\) is free and \(X\) is modular, then \(\rho_X\) is surjective.
\end{proposition}

\begin{proof}
We proceed by induction on \(n=\dim V\). If \(X=V\), then the target
of \(\rho_X\) is zero. This includes the case \(n=0\).
Suppose that \(X\ne V\) and that the assertion holds in all smaller
dimensions. Put \(C=\coker\rho_X\). We first show that \(C\) is
finite-dimensional over \(\C\).
Let \(Y\in L(\A)\) be nonzero. By modularity of \(X\),
condition~\eqref{eq:local-condition} holds, so \(\bar X=(X+Y)/Y\)
is modular in \(\overline{\A_Y}\).
This arrangement is free by Lemma~\ref{lem:local}.
Since \(\dim(V/Y)<n\), the induction hypothesis applied to
\(\overline{\A_Y}\) and \(\bar X\) gives the surjectivity of \(\rho_{\bar X}\).
Thus \(Q_Y C=0\) by~\eqref{eq:ann}.

For any \(\mathcal H\subseteq\A\), we claim that
\[
 \mathfrak m^k Q(\mathcal H)C=0,\qquad k=|\A\setminus\mathcal H|.
\]
We prove the claim by induction on \(k\).
For \(k=0\), we have \(\mathcal H=\A\), and the claim follows from
\(Q_V C=0\) since \(Q_V=Q(\A)\).
Suppose that \(k>0\) and put \(Y=\bigcap_{H\in\A\setminus\mathcal H}H\).
If \(Y\ne\{0\}\), every hyperplane of \(\A\) not containing \(Y\)
belongs to \(\mathcal H\). Thus \(Q_Y\mid Q(\mathcal H)\), so
\(Q(\mathcal H)C=0\). If \(Y=\{0\}\), the forms
\(\alpha_H\) with \(H\in\A\setminus\mathcal H\) span \(V^*\) and
hence generate \(\mathfrak m\).
For each such \(H\), the complement of \(\mathcal H\cup\{H\}\)
in \(\A\) has \(k-1\) elements. The induction hypothesis therefore gives
\(\mathfrak m^{k-1}\alpha_H Q(\mathcal H)C=0\).
Summing over \(H\in\A\setminus\mathcal H\) gives
\(\mathfrak m^k Q(\mathcal H)C=0\), as claimed.
Taking \(\mathcal H=\varnothing\), we have \(\mathfrak m^{|\A|}C=0\).
Since \(C\) is finitely generated over \(S/\mathfrak m^{|\A|}\), it is finite-dimensional
over \(\C\).

We next split off the Euler summands.
Choose a defining form \(\ell\in R\) of a hyperplane in
\(\overline{\A_X}\). Let \(\theta_E^V\) and \(\theta_E^W\) be the Euler
derivations on \(V\) and \(W\), respectively. We have
\(\rho_X(\theta_E^V)=1\otimes\theta_E^W\) and
\(\rho_X(\theta)(\ell)=\theta(\ell)\) for every \(\theta\in D(\A)\).
The graded projections onto the Euler summands of \(D(\A)\) and
\(S\otimes_R D(\overline{\A_X})\) are given by
\[
 \theta\longmapsto\frac{\theta(\ell)}{\ell}\theta_E^V,\qquad
 \delta\longmapsto\frac{\delta(\ell)}{\ell}(1\otimes\theta_E^W).
\]
Thus \(\rho_X\) maps the kernel of the first projection
into that of the second. The source and target of \(\rho_X\) are free
by hypothesis and Lemma~\ref{lem:local}, respectively, so both kernels
are graded free. Choosing homogeneous bases of the kernels and adjoining
the respective Euler derivations as first basis elements, we obtain
\([\rho_X]=\operatorname{diag}(1,N)\). Hence \(C\cong\coker N\),
where \(N\) has \(\dim W-1\) rows and \(n-1\) columns.

Suppose that \(C\ne0\). Then \(\coker N(0)\cong C/\mathfrak m C\ne0\),
since \(C=\mathfrak m C\) would imply \(C=\mathfrak m^{|\A|}C=0\).
As \(\rho_X\) is graded, \(N(0)\) has nonzero entries only between
basis elements of the same degree. Hence for some \(d\) the rows of
\(N(0)\) corresponding to target basis elements of degree \(d\) are
linearly dependent. After a change of basis in the \(\C\)-span of
these target basis elements, we may assume that one row of \(N(0)\) is zero.
Let \(f_1,\ldots,f_{n-1}\in\mathfrak m\) be the homogeneous entries of the
corresponding row of \(N\) and put \(J=(f_1,\ldots,f_{n-1})\).
Projection onto this coordinate maps \(\im N\) onto \(J\) and hence induces a
surjection of \(S\)-modules \(C\to S/J\).
Thus \(S/J\) is finite-dimensional over \(\C\).

Since \(J\) is homogeneous, we may choose homogeneous polynomials
\(u_1,\ldots,u_r\) whose classes form a \(\C\)-basis of \(S/J\).
Taking homogeneous components of degree \(k\), we obtain
\[
 S_k=\operatorname{span}_{\C}\{u_j:\deg u_j=k\}
      +\sum_{i:\,f_i\ne0} f_i S_{k-\deg f_i},
\]
where \(S_j=0\) for \(j<0\).
We show by induction on \(k\) that \(S_k\) is spanned by the nonzero
products \(u_j f_1^{a_1}\cdots f_{n-1}^{a_{n-1}}\) of degree \(k\).
For \(k=0\), we have \(S_{-\deg f_i}=0\) for each nonzero \(f_i\),
so the \(u_j\) of degree zero span \(S_0\).
Suppose that \(k>0\) and that the assertion holds in all smaller degrees.
For each nonzero \(f_i\) of degree at most \(k\), we have
\(0\le k-\deg f_i<k\) since \(f_i\in\mathfrak m\).
By induction, \(S_{k-\deg f_i}\) is spanned by such products of degree \(k-\deg f_i\).
Multiplication by \(f_i\) gives products of
degree \(k\), proving the assertion.

Thus \(S_{\le k}=\bigoplus_{\nu=0}^k S_\nu\) is spanned by the nonzero
products of degree at most \(k\). For each such product,
\(\sum_i a_i\le k\), so there are at most
\(\binom{n-1+k}{n-1}\) choices of the exponents for each \(j\).
It follows that
\[
 \binom{n+k}{n}=\dim_{\C}S_{\le k}\le r\binom{n-1+k}{n-1}.
\]
This would give \((n+k)/n\le r\) for every \(k\), a contradiction.
Hence \(C=0\).
\end{proof}
\par\endgroup

\pagebreak[3]
\begin{proof}[Proof of Theorem~\ref{thm:main}]
Suppose that \(\overline{\A_X}\) is free and \(\rho_X\) is surjective.
Lifting a homogeneous basis of \(D(\overline{\A_X})\) to elements of
\(D(\A)\) of the same degrees gives a graded splitting of the exact
sequence
\begin{equation}\label{eq:exact}
 0\longrightarrow K_X\longrightarrow D(\A)
 \xrightarrow{\ \rho_X\ } S\otimes_R D(\overline{\A_X})\longrightarrow 0.
\end{equation}
Since \(S\otimes_R D(\overline{\A_X})\) is free and \(K_X\) is a
graded direct summand of \(D(\A)\), it follows that \(\A\) is free
if and only if \(K_X\) is free.

If \(\overline{\A_X}\) and \(c\F_v\) are free, then \(K_X\) is free
by Proposition~\ref{prop:vertical} and \(\rho_X\) is surjective by
Proposition~\ref{prop:horizontal}. Hence \(\A\) is free.
Conversely, suppose that \(\A\) is free. Then \(\overline{\A_X}\)
is free by Lemma~\ref{lem:local}, and \(\rho_X\) is surjective by
Proposition~\ref{prop:reverse}. Thus \(K_X\) is free.
By Lemma~\ref{lem:line}\textit{(i)}, a homogeneous basis of \(K_X\)
specializes at \(x=sv\) to a basis of \(K_v\). Adjoining \(\theta_E\)
gives a basis of \(D(c\F_v)\) by~\eqref{eq:euler}.
\end{proof}

The proof of Theorem~\ref{thm:main} also gives the following relation
among the exponents.

\begin{corollary}\label{cor:exp}
If \(\A\) is free and \(X\) is modular, then for every \(v\in M(\overline{\A_X})\),
\begin{equation}\label{eq:exponents}
 \exps(\A)\uplus\{1\}=\exps(\overline{\A_X})\uplus\exps(c\F_v).
\end{equation}
\end{corollary}

\begin{proof}
Specializing at \(x=sv\) preserves the degrees of the basis elements
in Lemma~\ref{lem:line}\textit{(i)}. The assertion follows
from~\eqref{eq:euler} and~\eqref{eq:exact}, since the splitting
is graded and \(\deg\theta_E=1\).
\end{proof}

Let \(X\) now be an arbitrary flat of \(\A\).
For \(p\in V\), put \(Y_p=\bigcap_{H\in\A,\,p\in H}H\).

\begin{proof}[Proof of Theorem~\ref{thm:support}]
Let \(Y\in L(\A)\) with \(X+Y\notin L(\A)\) and choose \(p\in Y\)
with \(Q_Y(p)\ne0\). The hyperplanes of \(\A\) through \(p\) are
then precisely those containing \(Y\), so \(Y_p=Y\).
Every \(\theta\in D(\A)_p\) is tangent to these hyperplanes at \(p\),
so \(\theta(p)\in Y\). Hence
\((\rho_X)_p(\theta)(p)=\pi(\theta(p))\in\pi(Y)\).

Let \(Z\) be the intersection of the hyperplanes of \(\overline{\A_X}\)
through \(\pi(p)\). Since \(\pi^{-1}(Z)\) is a flat of \(\A\)
containing \(p\), we have \(Y\subseteq\pi^{-1}(Z)\). Thus
\(\pi(Y)\subseteq Z\). Equality would imply that
\(X+Y=\pi^{-1}(Z)\in L(\A)\).
Choose \(w\in Z\setminus\pi(Y)\) and regard \(w\) as a constant
derivation of \(R\). Let \(f\) be the product of the defining forms
of the hyperplanes in \(\overline{\A_X}\) not containing \(Z\).
Then \(fw\in D(\overline{\A_X})\) and \(f(\pi(p))\ne0\), so
\((1\otimes fw)(p)=f(\pi(p))w\notin\pi(Y)\).
Thus \((\rho_X)_p\) is not surjective. The closed set
\(\Supp_S(\coker\rho_X)\) contains the dense open subset
\(\{p\in Y:Q_Y(p)\ne0\}\) of \(Y\) and hence all of \(Y\).

Conversely, let \(p\) lie outside the union in~\eqref{eq:support}.
Since every flat containing \(Y_p\) contains \(p\),
\eqref{eq:local-condition} holds with \(Y=Y_p\).
Hence \(\bar X=(X+Y_p)/Y_p\) is modular in
\(\overline{\A_{Y_p}}\). Since \(\A\) is free, so is
\(\overline{\A_{Y_p}}\) by Lemma~\ref{lem:local}. Thus
\(\rho_{\bar X}\) is surjective by Proposition~\ref{prop:reverse}.
By~\eqref{eq:ann}, \(Q_{Y_p}\coker\rho_X=0\). Since \(Q_{Y_p}(p)\ne0\), we have
\((\coker\rho_X)_p=0\).
The last assertion follows since the union in~\eqref{eq:support} is empty
if and only if \(X\) is modular.
\end{proof}

\section{Applications}\label{sec:applications}

We first apply Theorem~\ref{thm:main} to Terao's conjecture.
If the conjecture fails, it already fails for arrangements with only
trivial modular flats.

\begin{corollary}\label{cor:terao}
Let \(\A\) and \(\A'\) be central arrangements in complex vector
spaces \(V\) and \(V'\), respectively, with
\(L(\A)\cong L(\A')\). Suppose that \(\A\) is free and \(\A'\) is not.
If \(n=|\A|=|\A'|\) is minimal among all such pairs, then neither
arrangement has a nontrivial modular flat.
\end{corollary}

\begin{proof}
Let \(\varphi\colon L(\A)\to L(\A')\) be an isomorphism.
Since \(\varphi\) preserves modularity~\cite[Lemma~2.3]{FP},
it suffices to consider \(\A\). Suppose that \(X\) is a nontrivial
modular flat of \(\A\) and put \(X'=\varphi(X)\). For
\(v\in M(\overline{\A_X})\) and \(v'\in M(\overline{\A'_{X'}})\), we have
\[
 L(\overline{\A_X})\cong L(\overline{\A'_{X'}}),\qquad
 L(c\F_v)\cong L(c\F'_{v'}).
\]
The first isomorphism is induced by the restriction of \(\varphi\)
to \([V,X]\), and the second follows from Falk and
Proudfoot~\cite[Theorem~2.4]{FP}.

Put \(b=|\A_X|=|\A'_{X'}|\). Since \(X\) is nontrivial, \(2\le b<n\).
Each base arrangement has \(b\) hyperplanes and each cone has
\(n-b+1\) by the argument following~\eqref{eq:diff}. Thus all four
arrangements have fewer than \(n\) hyperplanes.
By Theorem~\ref{thm:main}, \(\overline{\A_X}\) and \(c\F_v\) are free.
If either \(\overline{\A'_{X'}}\) or \(c\F'_{v'}\) were not free,
the corresponding pair would contradict the minimality of \(n\).
The same theorem now implies that \(\A'\) is free, a contradiction.
\end{proof}

\begingroup
\setlength{\abovedisplayskip}{7pt plus 2pt minus 3pt}
\setlength{\belowdisplayskip}{7pt plus 2pt minus 3pt}
We next consider the effect of a linear change of base on freeness and exponents.
Let \(X\) be a modular flat
of a free arrangement \(\A\) and write \(V=W\oplus X\) as before.
Let \(\G\) be a central arrangement in \(U\) and
\(\varphi\colon U\to W\) a linear map such that \(\varphi^{-1}(H)\in\G\)
for every \(H\in\overline{\A_X}\). Put
\(\widetilde{\varphi}(u,y)=(\varphi(u),y)\) for \((u,y)\in U\oplus X\)
and define
\begin{equation}\label{eq:change}
 \D=\{F\oplus X:F\in\G\}\cup
 \{\widetilde{\varphi}^{-1}(H):H\in\A\setminus\A_X\}.
\end{equation}

\begin{corollary}\label{cor:change}
\(\D\) is free if and only if \(\G\) is free. In this case,
\begin{equation}\label{eq:changedeg}
 \exps(\D)\uplus\exps(\overline{\A_X})=\exps(\G)\uplus\exps(\A).
\end{equation}
\end{corollary}

\begin{proof}
Let \(p\colon U\oplus X\to U\) be the projection and put
\(U_0=\bigcap_{F\in\G}F\). Since \(\varphi^{-1}(H)\in\G\) for every
\(H\in\overline{\A_X}\), we have
\(\varphi(U_0)\subseteq\bigcap_{H\in\overline{\A_X}}H=\{0\}\).
Put \(Z=U_0\oplus X\). The hyperplanes \(F\oplus X\) with \(F\in\G\)
intersect in \(Z\), and no hyperplane in the second set
in~\eqref{eq:change} contains \(X\). Thus
\(\D_Z=\{F\oplus X:F\in\G\}\) and
\(\overline{\D_Z}=\overline{\G_{U_0}}\) in \(U/U_0\).

Every \(E\in L(\D)\) has the form
\[
 E=\{(u,y):u\in F,\ (\varphi(u),y)\in Y\}
 \quad\text{for some }F\in L(\G),\ Y\in L(\A).
\]
Since \(X\) is modular, \(\pi(Y)\in L(\overline{\A_X})\). Hence
\(p(E)=F\cap\varphi^{-1}(\pi(Y))\in L(\G)\). In particular,
\(U_0\subseteq p(E)\), so \(Z+E=p^{-1}(p(E))\in L(\D)\).
Thus \(Z\) is modular.

\begin{samepage}
For \(u\in M(\G)\), the fiber of the quotient map
\(U\oplus X\to (U\oplus X)/Z\cong U/U_0\) over \(u+U_0\) is
\((u+U_0)\times X\). Since \(\varphi(U_0)=\{0\}\) and
\(\varphi(u)\in M(\overline{\A_X})\), the cone over the fiber
arrangement of \(\D\) is the product of \(c\F_{\varphi(u)}\) with
the empty arrangement in \(U_0\).
The first factor is free by Theorem~\ref{thm:main} applied to \(\A\).
Hence this cone is free, with \(\dim U_0\) additional zero exponents.
By the same theorem applied to \(\D\) and Lemma~\ref{lem:local},
\(\D\) is free if and only if \(\G\) is free.\par
\end{samepage}

Suppose that \(\G\) is free. Then \(\exps(\G)\) is obtained from
\(\exps(\overline{\G_{U_0}})\) by adjoining these \(\dim U_0\) zeros.
By~\eqref{eq:exponents} applied to \(\D\) at \(u+U_0\), we have
\[
 \exps(\D)\uplus\{1\}=\exps(\G)\uplus\exps(c\F_{\varphi(u)}).
\]
Comparing this with the corresponding formula for \(\A\) at
\(\varphi(u)\) gives~\eqref{eq:changedeg}.
\end{proof}

Suppose, for example, that \(\D\) is obtained from \(\A\) by adjoining
\(k\) new hyperplanes containing \(X\).
Taking \(U=W\), \(\varphi=\mathrm{id}_W\) and \(\G=\overline{\D_X}\)
in Corollary~\ref{cor:change}, we see that \(\D\) is free if and only if
\(\overline{\D_X}\) is free.
In particular, if \(X\) has codimension two, then \(\D\) is free for
any choice of these hyperplanes.
Indeed, the arrangements of lines \(\overline{\A_X}\) and \(\overline{\D_X}\)
are free with exponents \(\{1,b-1\}\) and \(\{1,b+k-1\}\), respectively,
where \(b=|\A_X|\).
It follows from~\eqref{eq:changedeg} that \(\exps(\D)\) is obtained from
\(\exps(\A)\) by replacing one occurrence of \(b-1\) by \(b+k-1\).
\par\endgroup

\pagebreak[3]
We now apply Corollary~\ref{cor:change} to the intermediate arrangements
of Orlik and Solomon~\cite[p.~345]{OS}. Let \(h,m\ge2\) and \(r\ge1\)
be integers. Let \(\G\) be a central arrangement in \(U\) and
\(\lambda_1,\ldots,\lambda_r\in U^*\) such that
\(0,\lambda_1(u)^h,\ldots,\lambda_r(u)^h\) are pairwise distinct
for every \(u\in M(\G)\). With coordinates \(y_1,\ldots,y_m\) on
\(\C^m\), define \(\D\) in \(U\oplus\C^m\) by
\[
 Q(\D)=Q(\G)\prod_{j=1}^m\prod_{i=1}^r(y_j^h-\lambda_i^h)
 \prod_{1\le j<k\le m}(y_j^h-y_k^h).
\]
Since the \(\lambda_i\) are nonzero and \(\lambda_i\ne\zeta\lambda_j\)
for \(i\ne j\) and \(\zeta^h=1\), this product is square-free.

\begin{corollary}\label{cor:gain}
\(\D\) is free if and only if \(\G\) is free. In this case,
\[
 \exps(\D)=\exps(\G)\uplus\{kh+1:r\le k\le r+m-2\}
 \uplus\{hr+(m-1)(h-1)\}.
\]
\end{corollary}

\begin{proof}
Let \(\A=\A_{r+m}^r(h)\) be the intermediate arrangement in
\(\C^r\oplus\C^m\). We obtain \(Q(\A)\) from the displayed product for \(Q(\D)\)
by replacing \(\lambda_i\) by \(x_i\)
and \(Q(\G)\) by
\(Q(\A_r^r(h))=x_1\cdots x_r\prod_{1\le i<j\le r}(x_i^h-x_j^h)\).
For \(X=\{x_1=\cdots=x_r=0\}\), we have
\(\overline{\A_X}=\A_r^r(h)\). Hager~\mbox{\cite[Example~4.2.2]{Hag}}
considered this projection for~\(\A_4^2(2)\).

We show that \(X\) is modular. Let \(Y\in L(\A)\).
The defining equations of \(Y\) have the form \(z=0\) or
\(z=\zeta z'\), where \(z,z'\) are coordinates and \(\zeta^h=1\).
Eliminate \(y_1,\ldots,y_m\) in turn. If \(y_j\) occurs, solve one
equation for \(y_j\) and substitute in the others. Since the \(h\)th
roots of unity form a group, the remaining equations have the same
two forms. An equation \(z=\zeta z\) is redundant if \(\zeta=1\)
and reduces to \(z=0\) otherwise.
At each step, every solution of the remaining equations extends to
a solution of the preceding system by assigning \(y_j\) its prescribed
value, or any value if it did not occur.
Thus the final equations define precisely \(\pi(Y)\).
Each has the form \(x_i=0\) or \(x_i=\zeta x_k\) with \(i\ne k\),
so \(\pi(Y)\in L(\overline{\A_X})\) and \(X\) is modular.

Put \(\varphi=(\lambda_1,\ldots,\lambda_r)\colon U\to\C^r\).
By assumption, \(\varphi(M(\G))\subseteq M(\overline{\A_X})\).
For \(H=\ker\alpha\in\overline{\A_X}\), we have \(\alpha\circ\varphi\ne0\).
Thus \(\varphi^{-1}(H)\) is a hyperplane contained in
\(\bigcup_{F\in\G}F\). Since \(\C\) is infinite, \(\varphi^{-1}(H)\in\G\).
The arrangement defined by~\eqref{eq:change} is precisely \(\D\).

By~\cite[Proposition~5.9\textit{(i)}]{MR}, \(\A\) is free with
\[
 \exps(\A)=\{kh+1:0\le k\le r+m-2\}\uplus\{hr+(m-1)(h-1)\}.
\]
For \(r\ge2\), the same proposition gives
\(\exps(\overline{\A_X})=\{kh+1:0\le k<r\}\). For \(r=1\), this follows
from \(D(\overline{\A_X})=\C[x_1]x_1\partial_{x_1}\).
By Corollary~\ref{cor:change}, \(\D\) is free if and only if \(\G\) is free.
In this case, canceling these \(r\) exponents in~\eqref{eq:changedeg}
gives the asserted formula.
\end{proof}

We return to the restriction map~\eqref{eq:rho} for an arbitrary flat \(X\)
of a central arrangement \(\A\) in \(V\).
The proof of Theorem~\ref{thm:support} shows that the inclusion from
right to left in~\eqref{eq:support} holds without assuming that \(\A\) is free.
In particular, if \(\Supp_S(\coker\rho_X)\) is empty, then \(X\) is modular.
Let \(L_2(\A)\) denote the set of flats of codimension two.
The following corollary shows that if \(K_X\) is free, then \(X\) is modular
if and only if \(X+Y\in L(\A)\) for every \(Y\in L_2(\A)\).

\begin{corollary}\label{cor:codim}
If \(K_X\) is free, then
\[
 \Supp_S(\coker\rho_X)=
 \bigcup_{\substack{Y\in L_2(\A)\\ X+Y\notin L(\A)}}Y.
\]
\end{corollary}

\begin{proof}
It remains to show that \((\rho_X)_p\) is surjective for \(p\)
outside the union. Recall that \(Y_p=\bigcap_{H\in\A,\,p\in H}H\).
Let \(\delta\in S\otimes_R D(\overline{\A_X})\).
Since \(Q_{Y_p}(p)\ne0\), it suffices to lift \(Q_{Y_p}\delta\).

Since \(K_X\) is free, we may apply Lemma~\ref{lem:congruence}
to~\eqref{eq:psi} with \(\delta\) replaced by \(Q_{Y_p}\delta\).
Fix \(U\) spanned by at most two of the forms \(\ell_{aj}\).
We need only solve the congruences for \(\delta\) corresponding to
the forms \(\ell_{aj}\in U\) vanishing at \(p\). Indeed, each remaining
\(\ell_{aj}\in U\) divides \(Q_{Y_p}\), so multiplying a solution by
\(Q_{Y_p}\) gives the required solution for \(Q_{Y_p}\delta\).

\pagebreak[3]
If no such form vanishes at \(p\), take \(g=0\).
A single congruence is solvable since \(\alpha_a\ne0\).
If two distinct forms \(\ell_{ai},\ell_{bj}\in U\) vanish at \(p\),
they span \(U\), so every form in \(U\) vanishes at \(p\).
For \(a\ne b\), the first case in the proof of
Proposition~\ref{prop:horizontal} applies.
Suppose that \(a=b\) and put \(Z=\ker\ell_{ai}\cap\ker\ell_{aj}\) and
\(\gamma=\beta_{aj}-\beta_{ai}\ne0\).
Since \(\alpha_a\ne0\), the equations \(\ell_{ai}(x,y)=\ell_{aj}(x,y)=0\) have
a common solution in \(y\) if and only if \(\beta_{ai}(x)=\beta_{aj}(x)\).
Thus \(\pi(Z)=\ker\gamma\). Since \(p\) lies outside the union and
\(Z\in L_2(\A)\) contains \(p\), the hyperplane \(X+Z=\pi^{-1}(\ker\gamma)\)
is a flat of \(\A\) and hence belongs to \(\A_X\).
It follows that \(\ker\gamma\in\overline{\A_X}\) and
\(\gamma\mid\delta(\gamma)\), so the second case in the proof of
Proposition~\ref{prop:horizontal} applies.
\end{proof}

\begingroup
\setlength{\abovedisplayskip}{6pt plus 2pt minus 3pt}
\setlength{\belowdisplayskip}{6pt plus 2pt minus 3pt}
\begin{example}\label{ex:braid}
The formula for the support in Corollary~\ref{cor:codim} may fail
if we replace the freeness of \(K_X\) by that of \(\A\).
Consider the braid arrangement \(\A=\{x_i=x_j:1\le i<j\le6\}\)
in \(V=\C^6\).
For \(0\le k\le5\), put \(\theta_k=\sum_{i=1}^6 x_i^k\partial_{x_i}\).
Since \(\theta_k(x_i-x_j)=x_i^k-x_j^k\in(x_i-x_j)\) for \(i<j\),
we have \(\theta_k\in D(\A)\).
The coefficient matrix of \(\theta_0,\ldots,\theta_5\) is a Vandermonde
matrix, so
\[
 \det(x_i^{j-1})_{1\le i,j\le6}
 =\prod_{1\le i<j\le6}(x_j-x_i)\smeq Q(\A).
\]
By Lemma~\ref{lem:det}, these derivations form an \(S\)-basis of \(D(\A)\).

Put
\[
 X=\{x_1=x_2,\ x_3=x_4,\ x_5=x_6\},\qquad
 Y=\{x_2=x_3,\ x_4=x_5,\ x_6=x_1\}.
\]
Since \(X\cap Y\) is the diagonal in \(\C^6\), we have \(\dim(X+Y)=5\).
The form \(\ell=\sum_{i=1}^6(-1)^i x_i\) vanishes on \(X\) and \(Y\).
Since \(\ell\) is not proportional to any \(x_i-x_j\), the hyperplane
\(X+Y=\ker\ell\) is not a flat of \(\A\).
The only hyperplanes of \(\A\) containing
\(Y\) are the three in its definition.
The restrictions of \(x_2-x_3\), \(x_4-x_5\) and \(x_6-x_1\) to \(X\)
are \(x_1-x_3\), \(x_3-x_5\) and \(x_5-x_1\), any two of which are
linearly independent.
Every flat \(F\) properly containing \(Y\) is the intersection of
at most two of these hyperplanes.
Thus the natural map \(X\to V/F\) is surjective, so \(X+F=V\).
It follows from~\eqref{eq:support} that \(Y\) is an irreducible component
of \(\Supp_S(\coker\rho_X)\).
Since \(Y\) has codimension three, Corollary~\ref{cor:codim} implies
that \(K_X\) is not free.
\end{example}
\par\endgroup

\end{document}